\documentclass[12pt, reqno]{amsproc}
\usepackage{setspace}
\usepackage{latexsym}
\usepackage{amssymb}
\usepackage{amsthm}
\usepackage{amsfonts}
\usepackage{amsmath}
\usepackage{amscd}
\usepackage{mathrsfs}
\usepackage{enumerate}
\usepackage{url, hyperref, doi}
\hypersetup{citecolor=blue, linkcolor=blue, colorlinks=true}
\usepackage{longtable, float, booktabs, cancel, cite, tikz, pgfmath, mathtools}
\usepackage[margin=1in]{geometry}
\usepackage{colonequals}
\usepackage{verbatim}

\newtheorem{thm}{Theorem}[section]
\newtheorem{cor}[thm]{Corollary}

\newtheorem{lem}[thm]{Lemma}

\theoremstyle{definition}
\theoremstyle{definition}
\theoremstyle{definition}

\newcommand{\calB}{\mathcal{B}}

\newcommand{\calL}{\mathcal{L}}

\newcommand{\calP}{\mathcal{P}}
\newcommand{\calQ}{\mathcal{Q}}
\newcommand{\calR}{\mathcal{R}}

\renewcommand\le{\leqslant}
\renewcommand\ge{\geqslant}

\newcommand{\Q}{\mathbb{Q}}

\newcommand{\tr}{{\rm tr \,}}
\newcommand{\im}{{\rm im \,}}
\newcommand{\I}{{\rm \, I \,}}

\newcommand{\one}{\mathbf{1}}
\newcommand{\Norm}[1]{\left\lVert #1 \right\rVert}

\begin{document}

\title{Nonexistence of generalized quadrangles of order $(s, s^2 - s)$ for $s \ge 3$}

\author{Eric Swartz}
\address[E. Swartz]{Department of Mathematics, William \& Mary, Williamsburg, VA 23187}
\email{\textcolor{blue}{\href{mailto:easwartz@wm.edu}{easwartz@wm.edu}}}

\begin{abstract}
A finite generalized quadrangle (GQ) of order $(s,t)$ is a point-line incidence structure in which any two distinct points are contained on at most one line; every point is incident with exactly $t+1$ lines; every line is incident with exactly $s+1$ points; and for every point $p$ and line $L$ not incident with $p$, there exists a unique point $q$ on $L$ collinear with $p$.  Beyond certain well-known combinatorial restrictions, such as $\sqrt{s} \le t \le s^2$ when both $s,t > 1$ and $(s+t) \mid st(s+1)(t+1)$, there are very few restrictions on the parameters.  In general, $t = s^2 - s$ satisfies these basic combinatorial restrictions, but not much else is known: there exists a GQ of order $(s, s^2 - s)$ when $s = 2$, but not when $s = 3$ by an unpublished result of Dixmier and Zara nor when $s = 4$ by a recent result of Plummer and Koval'.  In this paper, we prove that there is no GQ of order $(s, s^2 - s)$ (or, dually, $(s^2 - s, s)$) for any $s \ge 3$.
\end{abstract}

\maketitle

\section{Introduction}\label{sec:intro}

A \textit{finite generalized quadrangle} (GQ) $\calQ$ of order $(s,t)$ is a point-line incidence structure $(\calP, \calL, {\rm I})$, where $\calP$ is the (nonempty) set of \textit{points}, $\calL$ is the (nonempty) set of \textit{lines}, and $\I \subseteq \calP \times \calL$ is a point-line incidence relation (where we write both $p \I L$ and $L \I p$ to denote $(p,L) \in \I$) satisfying the following:
\begin{itemize}
 \item[(i)] Every point is incident with exactly $(t + 1)$ lines, and two distinct points are incident with at most one line.
 \item[(ii)] Every line is incident with exactly $(s + 1)$ points, and two distinct lines are incident with at most one point.
 \item[(iii)] (GQ Axiom) Given a point $p$ and a line $L$ not incident with $p$, there exists a unique pair $(p', L') \in \calP \times \calL$ such that $p \I L' \I p' \I L$.
\end{itemize}
Two points are said to be \textit{collinear} if there is a line incident with both points, and the GQ Axiom says that, given any point $p$ and line $L$ not incident with $p$, there exists a unique point $p'$ on $L$ collinear with $p$. This guarantees that the incidence geometry does not contain a triangle, but considering two noncollinear points shows that there are many quadrangles in the geometry (hence the name).  A generalized quadrangle with $s, t > 1$ is called \textit{thick}.  Note also that, assuming the existence of a generalized quadrangle of order $(s,t)$,  one can switch the role of points and lines in the definition to obtain a generalized quadrangle of order $(t,s)$, called the \textit{dual}.  For more information about finite generalized quadrangles, see the classical text of Payne and Thas \cite{PayneThas}.

Generally speaking, there are very few restrictions on the parameters $s$ and $t$.  Feit and (Graham) Higman \cite{FeitHigman} proved that $s+t$ must divide $st(s+1)(t+1)$, and (Donald) Higman \cite{Higman} proved that $\sqrt{s} \le t \le s^2$ when the GQ is thick.  In fact, if $t < s^2$, then $t \le s^2 - s$ \cite[1.2.5]{PayneThas}; more generally, see \cite[Section 1.2]{PayneThas} for proofs of all of these results.

The known examples of finite thick generalized quadrangles (up to duality) have orders $(q, q)$, $(q, q^2)$, $(q^2, q^3)$, and $(q-1, q+1)$, where $q$ is a prime power \cite{PayneThas}.  In particular, $t = s^2 - s$ satisfies the combinatorial restrictions, but existence is only confirmed or refuted in a few cases: when $s = 2$, $s^2 - s = 2$ and such a GQ is known to exist (see \cite[3.1.1(iii)]{PayneThas}), whereas it is known that no such GQ exists when $s = 3$ by unpublished work of Dixmier and Zara \cite{DixmierZara} (see \cite[6.2.2]{PayneThas} for a proof) or when $s = 4$ by recent work of Plummer and Koval' \cite{PlummerKoval}.  Perhaps due to the fact that $s^2 - s$ is the largest combinatorially feasible value of $t$ when $t < s^2$, such hypothetical GQs have been the subject of study.  Adm, Bergen, Ihringer, Jaques, Meagher, Purdy, and Yang \cite[Theorem 5.1, Lemma 5.2]{AdmEtAl} proved that a GQ of order $(s, s^2 - s)$ does not possess an ovoid if $s \equiv 3 \pmod 8$; if $s = \ell p^e + 1$, where $p$ is a prime with $p \equiv 3 \pmod 4$, $e$ odd, and $\ell \equiv 2 \pmod 4$; or if $s > 2$ and the automorphism group is transitive on points. Afton and the author \cite[Corollary 1.5]{AftonSwartz} proved that the automorphism group of a GQ of order $(s, s^2 - s)$ cannot be transitive on lines if $s > 2$ and $s^2 - s + 1$ is prime.

The purpose of this paper is to prove the following result, which settles the existence question of GQs of order $(s, s^2 - s)$ for all $s \ge 2$.

\begin{thm}
 \label{thm:main}
 For all $s \ge 3$, there does not exist a generalized quadrangle of order $(s, s^2 - s)$.
\end{thm}

Note that, by duality, Theorem \ref{thm:main} also implies that GQs of order $(t^2 - t, t)$ do not exist when $t > 2$.

An immediate byproduct of Theorem \ref{thm:main} and \cite[1.2.5]{PayneThas} is the following:

\begin{cor}
 \label{cor:main}
 For all $s \ge 3$, if there exists a generalized quadrangle of order $(s,t)$, where $t < s^2$, then $t \le s^2 - s - 1$.
\end{cor}

We remark that the upper bound for $t$ is attained when $s = 3$ \cite[3.1.3]{PayneThas}.

This paper is organized as follows.  Section \ref{sec:prelim} is dedicated to notation and preliminary results, and Section \ref{sec:main} is dedicated to the proof of Theorem \ref{thm:main}, which (perhaps unsurprisingly) relies heavily on linear algebraic techniques.  A Lean verification for the results in this paper is available at \url{doi.org/10.5281/zenodo.25728719}.

\section{Notation and Preliminary Results}\label{sec:prelim}

Throughout this paper, we will be considering a hypothetical thick generalized quadrangle of order $(s,s^2 - s)$ with point set $\calP$ and line set $\calL$.  We will occasionally abuse notation and view a line as a set of points; that is, if a point $p$ is incident with a line $L$, we will write $p \in L$.  For $x, y \in \calP$, we write $x \sim y$ if $x$ and $y$ are collinear; note that $x \sim x$.

For $B \subseteq \calP$, we define
\[ B^\perp \colonequals \{y \in \calP : y \sim x \text{ for all } x \in B\}.\]
When $B = \{x\}$, we abuse notation and write $x^\perp$ for $\{x\}^\perp$.

We will work in $\Q^\calP$, the vector space of functions from $\calP$ to $\Q$ with the usual dot product.  Define
\[ \calB \colonequals \{ f \in \Q^\calP : \sum_{x \in L} f(x) = 0 \text{ for all } L \in \calL \},\]
and, for a fixed $p \in \calP$, further define
\[ \calR_p \colonequals \{f \in \calB : f|_{p^\perp} = 0 \}.\]  The subspace $\calB$ is the set of weightings of the points that are balanced on lines; note that $\calB$ is the $-(s^2 - s + 1)$-eigenspace of the point graph of the GQ.  The subspace $\calR_p$ is the set of all weightings of the points of the subgeometry obtained by deleting the points in $p^\perp$ that sum to zero on the lines of the subgeometry and are then extended back to $\calP$ by giving weight $0$ to each point in $p^\perp$.

\begin{lem}
 \label{lem:sums}
 If $f \in \calB$,  then
 \begin{itemize}
  \item[(i)] $\sum_{x \in \calP}\limits f(x) = 0$;
  \item[(ii)] for a fixed $p \in \calP$, $\sum_{x \in p^\perp}\limits f(x) = -(s^2 - s) f(p)$.
 \end{itemize}
\end{lem}

\begin{proof}
Let $f \in \calB$.  Then,
\[ (t + 1) \sum_{x \in \calP} f(x) = \sum_{L \in \calL} \sum_{x \in L} f(x) = 0,\]
so
\begin{equation*}
 \sum_{x \in \calP} f(x) = 0,
\end{equation*}
proving (i).

Now, fix $p \in \calP$, and denote by $L_1, \dots, L_{s^2 - s +1}$ the lines through $p$.  Then, for $f \in \calB$,
\[ 0 = \sum_{j = 1}^{s^2 - s +1} \sum_{x \in L_j} f(x) = (s^2 - s) f(p) + \sum_{x \in p^\perp} f(x),\]
so
\begin{equation*}
 \sum_{x \in p^\perp} f(x) = -(s^2 - s) f(p).
\end{equation*}
\end{proof}

Fix $p \in \calP$.  Define
\[ e_p(x) \colonequals s\delta_{px} - \one_{x \in p^\perp} + \frac{1}{s+1},\]
where $\delta$ denotes the Kronecker delta function.  Note that
\[ (s + 1)e_p(x) = \begin{cases}
             s^2, &\text{ if } x = p,\\
             -s,  &\text{ if } x \neq p, x \sim p,\\
             1,   &\text{ if } x \notin p^\perp.
            \end{cases}
\]

\begin{lem}
 \label{lem:ep}
 Let $p \in \calP$.
 \begin{itemize}
  \item[(i)] $e_p \in \calB$;
  \item[(ii)] if $f \in \calB$, then $\langle e_p, f \rangle = s^2 f(p)$.
 \end{itemize}
 \end{lem}

\begin{proof}
Note that if $L$ is incident with $p$, then
\[ (s + 1) \sum_{x \in L} e_p(x) = \left(s^2 + s(-s) \right) = 0,\]
and, if $L$ is not incident with $p$, then
\[ (s + 1) \sum_{x \in L} e_p(x) = \left(-s + s(1) \right) = 0;\]
thus, for all points $p$, $e_p \in \calB$, proving (i).

Moreover, for any $f \in \calB$,
\begin{align*}
 \langle e_p, f \rangle &= \sum_{x \in \calP} e_p(x)f(x) \\
                        &= s \sum_{x \in \calP} \delta_{px} f(x) - \sum_{x \in \calP} \one_{x \in p^\perp} f(x) + \frac{1}{s + 1} \sum_{x \in \calP} f(x)\\
                        &= s f(p) - \sum_{x \in p^\perp} f(x)\\
                        &= s^2 f(p),
\end{align*}
proving (ii).
\end{proof}

Let $p \in \calP$ be fixed.  Define $F_p: \calB \to \Q^\calP$ by
\[ F_pf \colonequals sf - \sum_{y \in p^\perp}f(y)e_y + (s-1)f(p)e_p.\]

\begin{lem}
 \label{lem:Fp}
 Let $p \in \calP$.
 \begin{itemize}
  \item[(i)] For all $x \in \calP$ and $f \in \calB$, \[F_p f(x) = s\left(1 - \one_{x \in p^\perp}\right)f(x) + \sum_{y \in p^\perp \cap x^\perp} f(y) + (s - 1)f(p)\left(s\delta_{px} - \one_{x \in p^\perp} + 1\right).\]
  \item[(ii)] For all $f, g \in \calB$,
  \[ \langle F_pf, g \rangle = s \langle f,g \rangle - s^2 \sum_{y \in p^\perp} f(y)g(y) + s^2(s-1)f(p)g(p).\]
  In particular, $\langle F_p f, g \rangle = \langle f, F_p g \rangle$.
  \item[(iii)] For all $f \in \calB$, $F_p f \in \calR_p$.  Furthermore, if $f \in \calR_p$, then $F_p f = sf$.  In particular, $F_p/s$ is the orthogonal projection of $\calB$ onto $\calR_p$.
  \item[(iv)] If $q \in \calP$ and $f \in \calR_p$, then $F_qf(p) = (s - 1)f(q)$.
 \end{itemize}
\end{lem}

\begin{proof}
First, for $x \in \calP$, using Lemma \ref{lem:sums}(ii) for the third equality, we have
\begin{align*}
 F_pf(x) &= sf(x) - \sum_{y \in p^\perp} f(y)e_y(x) + (s - 1)f(p)e_p(x)\\
         &= sf(x) - \sum_{y \in p^\perp} f(y)\left(s\delta_{xy} - \one_{x \in y^\perp} + \frac{1}{s+1}\right) + (s - 1)f(p) \left(s\delta_{px} - \one_{x \in p^\perp} + \frac{1}{s+1}\right)\\
         &= s\left(1 - \one_{x \in p^\perp}\right)f(x) + \sum_{y \in p^\perp \cap x^\perp} f(y) + \frac{s^2 - s}{s + 1}f(p) + (s - 1)f(p) \left(s\delta_{px} - \one_{x \in p^\perp} + \frac{1}{s+1}\right)\\
         &= s\left(1 - \one_{x \in p^\perp}\right)f(x) + \sum_{y \in p^\perp \cap x^\perp} f(y) + (s - 1)f(p)\left(s\delta_{px} - \one_{x \in p^\perp} + 1\right),
\end{align*}
proving (i).

Next, for $f, g \in \calB$, Lemma \ref{lem:ep}(ii) gives
\begin{align*}
 \langle F_pf, g \rangle &= \sum_{x \in \calP} F_pf(x)g(x)\\
                         &= s\sum_{x \in \calP} f(x)g(x) - \sum_{y \in p^\perp} f(y) \sum_{x \in \calP} e_y(x)g(x) + (s-1)f(p) \sum_{x \in \calP} e_p(x)g(x)\\
                         &= s\langle f,g \rangle - \sum_{y \in p^\perp} f(y)\langle e_y, g \rangle + (s - 1) f(p) \langle e_p, g \rangle\\
                         &= s \langle f,g \rangle - s^2 \sum_{y \in p^\perp} f(y)g(y) + s^2(s-1)f(p)g(p);
\end{align*}
in particular, $\langle F_p f, g \rangle = \langle F_p g, f\rangle = \langle f, F_p g \rangle$, proving (ii).

For (iii), note that
\[ F_pf(p) = 0 + \sum_{y \in p^\perp}f(y) + (s-1)f(p)(s -1 + 1) = -(s^2 - s)f(p) + (s^2 - s)f(p) = 0,\]
and, if $x \neq p$, $x \in p^\perp$, and $L$ is the unique line through $x$ and $p$, then $L = p^\perp \cap x^\perp$ and so
\[ F_pf(x) = 0 + \sum_{y \in L} f(y) + (s-1)f(p)(-1 + 1) = 0.\]
Since $F_p f \in \calB$ by linearity and Lemma \ref{lem:ep}(i), this shows that $F_pf \in \calR_p$.  Furthermore, if $f \in \calR_p$, then
\[ F_pf = sf - \sum_{y \in p^\perp}f(y)e_y + (s-1)f(p)e_p = sf.\]
Hence, $F_p/s$ is the orthogonal projection of $\calB$ onto $\calR_p$.

Finally, we divide into cases for (iv).  When $q \in p^\perp$, $f(q) = 0$ since $f \in \calR_p$, and $F_qf(p) = 0$ since $F_q f \in \calR_q$ by (iii) and $p \in q^\perp$; thus, $F_q f(p) = (s - 1)f(q)$ when $q \in p^\perp$.  If $q \notin p^\perp$, then, since $f \in \calR_p$, we have
 \begin{align*}
  F_qf(p) &= s(1 - \one_{p \in q^\perp})f(p) + \sum_{y \in q^\perp \cap p^\perp} f(y) + (s-1)f(q)(s\delta_{qp} - \one_{p \in q^\perp} + 1)\\
          &= (s-1)f(q),
 \end{align*}
proving (iv).
\end{proof}

Define $k_{p,x} \colonequals F_pe_x$ and $K_p(x,y) \colonequals k_{p,x}(y)$.

\begin{lem}
 \label{lem:kp}
 Let $p \in \calP$.
 \begin{itemize}
  \item[(i)] For all $x \in \calP$, $k_{p,x} \in \calR_p$.
  \item[(ii)] For $x \in \calP$ and $g \in \calR_p$, $\langle k_{p,x}, g \rangle = s^3 g(x)$.
  \item[(iii)] For $x,y \in \calP$, $\langle k_{p,x}, k_{p,y} \rangle = s^3 K_p(x,y)$.
  \item[(iv)] When viewed as a $|\calP| \times |\calP|$ matrix, $K_p$ is symmetric, and $K_p/s^3$ fixes $\calR_p$.  That is, $K_p/s^3$ is the orthogonal projection from $\Q^\calP$ onto $\calR_p$.
  \item[(v)] For any $x, y \in \calP$,
            \[ k_{p,x}(y) = K_p(x,y) = \begin{cases}
               0, &\text{ if } x \in p^\perp \text{ or } y \in p^\perp,\\
               s-1, &\text{ if } x = y \notin p^\perp,\\
               -1, &\text{ if } x, y \notin p^\perp, x \neq y, x \sim y,\\
               s - \left|\{p,x,y\}^\perp\right|, &\text{ if } x,y \notin p^\perp, x \nsim y.
              \end{cases}\]
 \end{itemize}
\end{lem}

\begin{proof}
First, (i) follows immediately from the definition of $k_{p,x}$ and Lemma \ref{lem:Fp}(iii).
For $g \in \calR_p$,
\begin{equation*}
 \langle k_{p,x}, g \rangle = s\langle e_x, g \rangle - s^2 \sum_{y \in p^\perp} e_x(y) g(y) + s^2(s-1)e_x(p)g(p) = s^3 g(x),\end{equation*}
proving (ii).  Furthermore,
\[ \langle k_{p,x}, k_{p,y} \rangle = \langle k_{p,y}, k_{p,x} \rangle = s^3 k_{p,x}(y) = s^3 K_p(x,y),\]
proving (iii).  Thus, viewing $K_p$ as a $|\calP| \times |\calP|$ matrix, $K_p$ is symmetric.  Now, for $x \in \calP$, row $x$ of $K_p$ is
\[(k_{p,x}(y))_{y \in \calP} = k_{p,x} \in \calR_p\]
by (i).  By symmetry, each column of $K_p$ belongs to $\calR_p$, so the image lies in $\calR_p$. By (ii) shows that $(K_p/s^3)g = g$ for all $g \in \calR_p$; hence, $K_p/s^3$ is the orthogonal projection from $\Q^\calP$ onto $\calR_p$, proving (iv).

Finally, if either $x$ or $y$ is in $p^\perp$, then $K_p(x,y) = 0$, and for $x, y \notin p^\perp$, we have
\begin{align*}
 K_p(x,y) &= F_pe_x(y)\\
          &= s(1 - \one_{y \in p^\perp})e_x(y) + \sum_{z \in p^\perp \cap y^\perp}e_x(z) + (s-1)e_x(p)(s\delta_{py} - \one_{y \in p^\perp} + 1)\\
          &= s\left(s\delta_{xy} - \one_{y \in x^\perp} + \frac{1}{s+1}\right) + \sum_{z \in p^\perp}\one_{z \in y^\perp}\left(s\delta_{xz} - \one_{z \in x^\perp} + \frac{1}{s+1}\right)\\
          &\text{          }\quad\quad\quad+ (s-1)\left(s\delta_{xp} - \one_{p \in x^\perp} + \frac{1}{s+1}\right)\\
          &= s^2\delta_{xy} - s\one_{y \in x^\perp} + \frac{s}{s+1} - \sum_{z \in p^\perp}\one_{z \in x^\perp}\one_{z \in y^\perp} + \frac{s^2 - s + 1}{s+1} + \frac{s-1}{s+1}\\
          &= s^2\delta_{xy} - s\one_{y \in x^\perp} + s - \left|\{p,x,y\}^\perp\right|;\\
\end{align*}
note that $|\{p,x,y\}^\perp|$ denotes the number of points collinear with all three of $p$, $x$ and $y$.  In the case when $x = y$, $|\{p,x,y\}^\perp| = s^2 - s + 1$, and, in the case when $x \neq y$ and $x \sim y$, $|\{p,x,y\}^\perp| = 1$.  In the case when $x \nsim y$, $|\{p,x,y\}^\perp|$ is the number of \textit{centers} of the \textit{triad} $\{p,x,y\}$.  Indeed, we can express the values of $K_p$ more simply as follows:
\[ K_p(x,y) = \begin{cases}
               0, &\text{ if } x \in p^\perp \text{ or } y \in p^\perp,\\
               s-1, &\text{ if } x = y \notin p^\perp,\\
               -1, &\text{ if } x, y \notin p^\perp, x \neq y, x \sim y,\\
               s - \left|\{p,x,y\}^\perp\right|, &\text{ if } x,y \notin p^\perp, x \nsim y,
              \end{cases}
\]
completing the proof.
\end{proof}

Fix $p \in \calP$.  For any $f \in \calR_p$ and any $q \in \calP$, define $D_q: \calR_p \to \calR_q$ by
\[ D_qf = F_qf - f(q)k_{q,p}.\]
Note that $D_q$ is well defined by the definitions of $F_q$ and $k_{q,p}$ and the fact that $\calR_q$ is a subspace.

\begin{lem}
 \label{lem:Dq}
 For all $p,q \in \calP$ and $f \in \calR_p$, $D_q f(p) = 0$.
\end{lem}

\begin{proof}
Note that if $q \in p^\perp$, then $f(q) = 0$ and $F_qf \in \calR_q$, so $D_qf(p) = 0$.  When $p \nsim q$, using Lemma \ref{lem:Fp}(iv), we see that
\[ D_qf(p) = F_qf(p) - f(q)k_{q,p}(p) = (s - 1)f(q) - f(q) K_q(p,p) = (s-1)f(q) - f(q)(s - 1) = 0.\]
Hence, $D_qf(p) = 0$ in any case, as desired.
\end{proof}

With $p \in \calP$ still fixed, for any $f \in \calR_p$ and $q \in \calP$, define $d_q: \calR_p \to \Q$ by
\[ d_q(f) = \Norm{f}^2 - s\sum_{y \in q^\perp}f(y)^2.\]

\begin{lem}
 \label{lem:normDqf}
 If $f,g \in \calR_p$, then
 \begin{itemize}
 \item[(i)] $\langle D_qf, g \rangle = s\left( \langle f,g \rangle - s \sum_{y \in q^\perp}\limits f(y)g(y)\right),$
 \item[(ii)] $\Norm{D_qf}^2 = s^2d_q(f)$.
 \end{itemize}
 In particular, $d_q(f) \ge 0$, with equality exactly when $D_qf = 0$.
\end{lem}

\begin{proof}
 As noted above, $D_qf \in \calR_q$, and $D_qf(p) = 0$ by Lemma \ref{lem:Dq}.  Now, by Lemmas \ref{lem:Fp}(ii), \ref{lem:ep}(ii), and \ref{lem:Fp}(iv),
\[ \langle k_{q,p}, g \rangle = \langle F_qe_p, g \rangle = \langle e_p, F_q g \rangle = s^2F_qg(p) = s^2(s-1)g(q).\]
So, by Lemma \ref{lem:Fp}(ii),
 \begin{align*}
  \langle D_qf, g \rangle &= \langle F_qf, g \rangle - f(q)\langle k_{q,p},g \rangle\\
                          &= s \langle f,g \rangle - s^2 \sum_{y \in q^\perp} f(y)g(y) + s^2(s-1)f(q)g(q) - f(q)s^2(s-1)g(q)\\
                          &= s\left( \langle f,g \rangle - s \sum_{y \in q^\perp}f(y)g(y)\right),
 \end{align*}
proving (i).

Finally, by Lemmas \ref{lem:Fp}(ii), \ref{lem:kp}(ii), \ref{lem:Fp}(iii), \ref{lem:Dq} and by (i), we have
\begin{align*}
 \Norm{D_qf}^2 &= \langle D_q f, D_q f \rangle\\
               &= \langle F_q f, D_q f \rangle - f(q)\langle k_{q,p}, D_q f \rangle\\
               &= \langle f, F_q D_q f \rangle - f(q)\cdot s^3D_qf(p)\\
               &= \langle f, sD_q f \rangle\\
               &= s\langle D_q f, f \rangle\\
               &= s^2 \langle f,f \rangle - s^3 \sum_{y \in q^\perp} f(y)^2\\
               &= s^2 d_q(f),
\end{align*}
as desired.
\end{proof}

\begin{lem}
 \label{lem:Dqkpx}
 If $x \in q^\perp$, then $D_qk_{p,x} = 0$.
\end{lem}

\begin{proof}
 First, $k_{p,x} \in \calR_p$ by Lemma \ref{lem:kp}(i). Let $x \in p^\perp$. By Lemma \ref{lem:kp}(v), for $y \in \calP$,
 \[ k_{p,x}(y) = K_p(x,y) = 0.\]
 Thus, in this case, $k_{p,x} = 0$, and hence $D_q k_{p,x} = 0$.

 Otherwise, let $L$ be a line containing $x,q$ (any line through $q$ suffices if $x = q$).  Then,
 \begin{align*}
  \sum_{z \in L} d_z(k_{p,x}) &= \sum_{z \in L} \left(\Norm{k_{p,x}}^2 - s \sum_{y \in z^\perp} k_{p,x}(y)^2\right)\\
                              &= (s + 1)\Norm{k_{p,x}}^2 - s \sum_{z \in L}\sum_{y \in z^\perp} k_{p,x}(y)^2\\
                              &= (s + 1)\Norm{k_{p,x}}^2 - s \left( \sum_{y \in \calP} k_{p,x}(y)^2  + s \sum_{y \in L} k_{p,x}(y)^2\right)\\
                              &= \Norm{k_{p,x}}^2 - s^2 \sum_{y \in L} k_{p,x}(y)^2.
 \end{align*}
 Since $x \notin p^\perp$, $p \notin L$ and the unique point $z$ on $L$ collinear with $p$ differs from $x$.  By Lemma \ref{lem:kp}(v), $k_{p,x}(z) = 0$ and $k_{p,x}(x) = s-1$.  Since $k_{p,x} \in \calB$, $\sum_{y \in L} k_{p,x}(y) = 0$, and so
 \begin{align*}
  \sum_{y \in L} k_{p,x}(y)^2 + s + 1 &= \sum_{y \in L} (k_{p,x}(y) + 1)^2\\
                                      &\ge (k_{p,x}(x) + 1)^2 + (k_{p,x}(z) + 1)^2\\
                                      &= s^2 + 1.
 \end{align*}
Thus, the line $L$ contributes at least $s(s-1)$ to the squared norm.  By Lemma \ref{lem:kp}(iii), (v), $\Norm{k_{p,x}}^2 = s^3(s-1)$, so
\[ \sum_{z \in L} d_z(k_{p,x}) = \Norm{k_{p,x}}^2 - s^2 \sum_{y \in L} k_{p,x}(y)^2 \le s^3(s-1) - s^2\cdot s(s-1) = 0.\]
On the other hand, $d_z(k_{p,x}) \ge 0$ for all $z \in L$ by Lemma \ref{lem:normDqf}.  Therefore, $d_q(k_{p,x}) = 0$, and, by Lemma \ref{lem:normDqf}, $D_qk_{p,x} = 0$.
\end{proof}

\section{Proof of Theorem \ref{thm:main}}\label{sec:main}

This section is dedicated to the proof of the main result.

\begin{proof}[Proof of Theorem \ref{thm:main}]
 Let $u \in \calP$, and choose $p,q \in u^\perp - \{u\}$ such that $p$ and $q$ are on distinct lines incident with $u$, so that $p$ and $q$ are not collinear.

 Let $x \in q^\perp$ and $y \in \calP$.  By Lemma \ref{lem:kp}(i), $k_{p,x}, k_{p,y} \in \calR_p$.  By Lemma \ref{lem:Dqkpx}, $D_q k_{p,x} = 0$, so $\langle D_q k_{p,x}, k_{p,y} \rangle = 0$.  On the other hand, by Lemmas \ref{lem:normDqf}(i), \ref{lem:kp}(iii),
 \begin{align*}
 \langle D_q k_{p,x}, k_{p,y} \rangle &= s \left(\langle k_{p,x}, k_{p,y} \rangle - s\sum_{z \in q^\perp} k_{p,x}(z)k_{p,y}(z)\right)\\
                                      &= s\left(s^3 K_p(x,y) - s\sum_{z \in q^\perp} K_p(x,z)K_p(y,z)\right).\\
 \end{align*}
 Since $K_p(y,z) = K_p(z,y)$ by Lemma \ref{lem:kp}(iv), putting these together we have
 \begin{equation}
 \label{eq:Kp}
 s^2 K_p(x,y) = \sum_{z \in q^\perp} K_p(x,z) K_p(z,y).
 \end{equation}

We consider the matrix
\[Q \colonequals \frac{1}{s^2} (K_p(x,y))_{x,y \in q^\perp};\]
equation \eqref{eq:Kp} shows that $Q^2 = Q$.  Thus, $Q$ is idempotent, meaning it acts as the identity on its image and as the zero map on its kernel.  Thus, $\tr Q = \dim \im Q$ is an integer.

On the other hand, $|q^\perp| = s(s^2 - s + 1) + 1 = s^3 - s^2 + s + 1$, and, since $p \nsim q$, $|p^\perp \cap q^\perp| = s^2 - s + 1$.  By Lemma \ref{lem:kp}(v), this means that $Q$ has exactly $(s^3 - s^2 + s + 1) - (s^2 - s + 1) = s^3 - 2s^2 + 2s$ nonzero diagonal entries equal to $(s-1)/s^2$.  Hence,
\[ \tr Q = (s^3 - 2s^2 + 2s)\cdot \frac{s-1}{s^2} = s^2 - 3s + 4 - \frac{2}{s},\]
which is only an integer when $s \le 2$.  Therefore, no generalized quadrangle of order $(s, s^2 - s)$ exists when $s \ge 3$.
\end{proof}

\section*{Declaration of generative AI use}

This work was supported in part by a grant of access to OpenAI models through the ChatGPT for Academic Researchers program.  The main ideas for the proofs come from ChatGPT Astra 6.2 and 6.3, and ChatGPT Astra 6.3 was used to formalize the results of this paper in Lean.  The article was written by the author, and the author assumes full responsibility for the contents. \\

\bibliographystyle{plainurl}
\bibliography{GQnonexistence}

\begin{thebibliography}{1}

\bibitem{AdmEtAl}
Mohammad Adm, Ryan Bergen, Ferdinand Ihringer, Sam Jaques, Karen Meagher,
  Alison Purdy, and Boting Yang.
\newblock Ovoids of generalized quadrangles of order {$(q,q^2-q)$} and
  {D}elsarte cocliques in related strongly regular graphs.
\newblock {\em J. Combin. Des.}, 26(5):249--263, 2018.
\newblock \href {https://doi.org/10.1002/jcd.21598}
  {\path{doi:10.1002/jcd.21598}}.

\bibitem{AftonSwartz}
Santana~F. Afton and Eric Swartz.
\newblock On prime order automorphisms of generalized quadrangles.
\newblock {\em Algebr. Comb.}, 3(1):143--160, 2020.
\newblock \href {https://doi.org/10.5802/alco.89} {\path{doi:10.5802/alco.89}}.

\bibitem{DixmierZara}
Suzanne Dixmier and Fran\c{c}ois Zara.
\newblock {\'E}tude d'un quadrangle g\'en\'eralis\'e autour de deux de ses
  points non li\'es.
\newblock preprint, 1976.

\bibitem{FeitHigman}
Walter Feit and Graham Higman.
\newblock The nonexistence of certain generalized polygons.
\newblock {\em J. Algebra}, 1:114--131, 1964.
\newblock \href {https://doi.org/10.1016/0021-8693(64)90028-6}
  {\path{doi:10.1016/0021-8693(64)90028-6}}.

\bibitem{Higman}
Donald~G. Higman.
\newblock Partial geometries, generalized quadrangles and strongly regular
  graphs.
\newblock In {\em Atti del {C}onvegno di {G}eometria {C}ombinatoria e sue
  {A}pplicazioni ({U}niv. {P}erugia, {P}erugia, 1970)}, pages 263--293. Univ.
  Perugia, Perugia, 1971.

\bibitem{PayneThas}
Stanley~E. Payne and Joseph~A. Thas.
\newblock {\em Finite generalized quadrangles}.
\newblock EMS Series of Lectures in Mathematics. European Mathematical Society
  (EMS), Z\"urich, second edition, 2009.
\newblock \href {https://doi.org/10.4171/066} {\path{doi:10.4171/066}}.

\bibitem{PlummerKoval}
Dylan Plummer and Anton Koval'.
\newblock There is no generalized quadrangle of order (4,12).
\newblock preprint, 17 December 2026.
\newblock version 1.0, Zenodo, CC BY 4.0.
\newblock \href {https://doi.org/10.5281/zenodo.25393020}
  {\path{doi:10.5281/zenodo.25393020}}.

\end{thebibliography}

\end{document}